\documentclass[11pt]{article}
\usepackage[margin=1in]{geometry}
\usepackage{amsmath,amssymb,amsthm}
\usepackage{enumitem}
\usepackage{booktabs,array}
\usepackage{xcolor}
\usepackage{newunicodechar}
\newunicodechar{∀}{\ensuremath{\forall}}
\newunicodechar{ε}{\ensuremath{\varepsilon}}
\newunicodechar{∃}{\ensuremath{\exists}}
\newunicodechar{ℕ}{\ensuremath{\mathbb N}}
\newunicodechar{₀}{\ensuremath{_0}}
\newunicodechar{≤}{\ensuremath{\le}}
\newunicodechar{→}{\ensuremath{\to}}
\newunicodechar{≃}{\ensuremath{\simeq}}
\usepackage[colorlinks=true,linkcolor=blue!50!black,urlcolor=blue!50!black,citecolor=blue!50!black]{hyperref}

\newtheorem{theorem}{Theorem}
\newtheorem{lemma}{Lemma}
\theoremstyle{remark}
\newtheorem*{remark}{Remark}

\newcommand{\E}{\mathbb{E}}
\newcommand{\Ghat}{\widehat{G}}
\renewcommand{\Pr}{\mathbb{P}}

\title{Distinct partial sums of a random ordering of a finite abelian group:\\ a proof of Lev's conjecture}
\author{Andrei Brasoveanu\\[2pt]\small Independent researcher\\\small\href{mailto:abrasoveanu@protonmail.com}{\texttt{abrasoveanu@protonmail.com}}}
\date{}

\begin{document}
\maketitle

\begin{abstract}
Let $G$ be a finite abelian group of order $n$, let $(x_1,\dots,x_n)$ be a uniformly random ordering of its elements, and let $N$ be the number of distinct partial sums $x_1+\dots+x_k$, $1\le k\le n$. We show that
\[
\E(N)=n\Bigl(1-\bigl(1-\tfrac1n\bigr)^{n}\Bigr)+O(\log n)=\bigl(1-e^{-1}\bigr)n+O(\log n),
\]
uniformly over finite abelian groups of order $n$, proving a conjecture of Lev. We then identify the second-order term $(|G[2]|-1)/(e(n-1))$, with error $O(\log^2n/n)$, which explains the group dependence seen in simulations and bounds it by $1/e$, and show that $\mathrm{Var}(N)=(e^{-1}-2e^{-2})n+O(\log^2n)$. The main tool is a Cauchy-integral bound for joint character sums over disjoint random blocks, which rests on the fact that a nontrivial character sums to zero over $G$. Theorems~1--3, all lemmas and all remarks have been formally verified in Lean~4 with Mathlib, with explicit constants (Section~\ref{sec:lean}). The numerical sections report experiments; they are not used in any proof.
\end{abstract}



\section{Introduction}

Lev~\cite[Section~1]{Lev} conjectured $\E(N)=(1-e^{-1}+o(1))n$, by analogy with the occupancy problem in which $n$ balls are thrown into $n$ urns, and proved $\E(N)>n/e$~\cite[Theorem~3]{Lev}. His motivation was the question of how many residues modulo a prime $p$ occur among $1!,2!,\dots,(p-1)!$, which becomes a question about the partial sums of one particular ordering of the cyclic group $C_{p-1}$; our results concern a uniformly random ordering and say nothing about that specific sequence. For a closely related problem, the number of distinct sums (or differences) of consecutive vertices along a uniformly random Hamiltonian cycle of the complete graph on $G$, Lev~\cite[Theorems~3 and~7]{LevH} proved the expected value is $(1-e^{-1})|G|+O(1)$ with an absolute constant, for sums and for differences. Partial sums of a random ordering are harder, because each partial sum depends on all earlier elements. Berend, Mamana and Robinson~\cite{BMR} recently proved
\[
\tfrac12 n+O(1)\le \E(N)\le \tfrac{1+\log 2}{2}\,n+O(\log n).
\]

\begin{theorem}\label{thm:main}
As $n\to\infty$, uniformly over finite abelian groups $G$ of order $n$,
\[
\E(N)=n\Bigl(1-\bigl(1-\tfrac1n\bigr)^{n}\Bigr)+O(\log n).
\]
\end{theorem}

The proof has three parts.
\begin{enumerate}[nosep]
\item Bonferroni inequalities reduce $\E(N)$ to the collision moments $C_r$, which count $r$-tuples of times with equal partial sums (Section~\ref{sec:reduction}).
\item Joint character averages over $r-1$ disjoint random blocks are bounded by $(n+1)^{r}e^{-M/2}$, where $M$ is the smallest block size (Lemma~\ref{lem:key}).
\item Tuples with a small block are handled by conditioning on all but one marked element in each small block (Lemma~\ref{lem:small}).
\end{enumerate}

\section{Reduction to collision moments}\label{sec:reduction}

Write $S_k=x_1+\dots+x_k$ and, for $g\in G$, $H_g=\#\{k\in[1,n]:S_k=g\}$. Then $N=\#\{g:H_g\ge1\}$ and $\sum_g H_g=n$. For every integer $H\ge0$ and $R\ge1$,
\[
\sum_{r=1}^{R}(-1)^{r-1}\binom{H}{r}=\mathbf 1[H\ge1]-(-1)^{R}\binom{H-1}{R}\mathbf 1[H\ge1],
\]
so the truncated sum is at least $\mathbf 1[H\ge1]$ for odd $R$ and at most $\mathbf 1[H\ge1]$ for even $R$, and it differs from $\mathbf 1[H\ge1]$ by at most $\binom{H-1}{R}\le\binom{H}{R+1}$. Define
\[
C_r=\sum_{g\in G}\E\binom{H_g}{r}=\E\,\#\{k_1<\dots<k_r:\ S_{k_1}=\dots=S_{k_r}\}.
\]
Summing over $g$, for every $R\ge1$,
\begin{equation}\label{eq:bonf}
\Bigl|\E(N)-\sum_{r=1}^{R}(-1)^{r-1}C_r\Bigr|\le C_{R+1},\qquad C_1=n.
\end{equation}

\paragraph{Blocks.} Fix $k_1<\dots<k_r$. For $1\le i\le r-1$ let $B_i$ be the set of elements in positions $k_i+1,\dots,k_{i+1}$, of size $\ell_i=k_{i+1}-k_i$. Let $B_0$ be the set of elements in positions $1,\dots,k_1$ and $k_r+1,\dots,n$, of size $\ell_0=n-\sum_{i\ge1}\ell_i\ge k_1\ge1$. Writing $\sigma(B)$ for the sum of a set $B$, the partial sums at $k_1,\dots,k_r$ coincide exactly when $\sigma(B_i)=0$ for all $i\ge1$. Since the ordering is uniform, $(B_0,\dots,B_{r-1})$ is a uniformly random ordered partition of $G$ with sizes $(\ell_0,\dots,\ell_{r-1})$. Hence
\[
C_r=\sum_{k_1<\dots<k_r}P(\ell),\qquad P(\ell)=\Pr\bigl[\sigma(B_1)=\dots=\sigma(B_{r-1})=0\bigr].
\]
If $P(\ell)$ were exactly $n^{-(r-1)}$, we would have $C_r=\binom nr n^{1-r}$, and the full alternating sum would equal $n(1-(1-1/n)^n)$ exactly.

\section{Character expansion}\label{sec:char}

We work in a slightly more general setting, which Section~\ref{sec:small} reuses. Let $W\subseteq G$ with $|W|=m=n-s$, and let $(A_0,A_1,\dots,A_k)$ be a uniformly random ordered partition of $W$ with sizes $w_0,\dots,w_k\ge1$. The class $A_0$ is the \emph{free class} and carries no condition. For targets $h_1,\dots,h_k\in G$, orthogonality of the characters of $G$ gives
\begin{equation}\label{eq:expand}
\Pr\bigl[\sigma(A_i)=h_i\ (1\le i\le k)\bigr]=n^{-k}\sum_{\chi_1,\dots,\chi_k\in\Ghat}\ \prod_{i=1}^{k}\overline{\chi_i(h_i)}\;T_W(\chi),\qquad
T_W(\chi)=\E\prod_{i=1}^{k}\chi_i\bigl(\sigma(A_i)\bigr).
\end{equation}
Set $\chi_0=1$. Writing $c(x)$ for the class containing $x$,
\[
T_W(\chi)=\E\prod_{x\in W}\chi_{c(x)}(x)=\binom{m}{w_0,\dots,w_k}^{-1}\,[t_1^{w_1}\cdots t_k^{w_k}]\prod_{x\in W}\Bigl(1+\sum_{i=1}^{k}t_i\chi_i(x)\Bigr).
\]
The trivial tuple gives $T_W=1$. The setting of Section~\ref{sec:reduction} is $W=G$, $s=0$, $A_i=B_i$ and $h_i=0$.

\begin{remark}
When $W=G$, translating every element by $y\in G$ preserves the distribution and multiplies $T_G(\chi)$ by $\prod_i\chi_i(y)^{w_i}$. So $T_G(\chi)=0$ unless $\prod_i\chi_i^{w_i}=1$, which extends Lemma~3.7 of~\cite{BMR}. This fact is not needed below.
\end{remark}

\section{The key lemma}\label{sec:key}

\begin{lemma}\label{lem:key}
In the setting of Section~\ref{sec:char}, let $M=\min_{0\le i\le k}w_i$ and assume $s\le m$ (otherwise the bound below exceeds $1\ge|T_W(\chi)|$). If $\chi_i\ne1$ for some $i\ge1$, then
\[
|T_W(\chi)|\le (m+1)^{k+1}\exp\Bigl(-\frac{M(m-s)}{2m}\Bigr).
\]
\end{lemma}

\begin{proof}
\emph{Step 1 (Cauchy bound).} Let $F(t)=\prod_{x\in W}(1+\sum_i t_i\chi_i(x))$. On the torus $|t_i|=\rho_i:=w_i/w_0$, Cauchy's formula gives $|[t^w]F|\le\max_\theta|F(\rho e^{i\theta})|/\prod_i\rho_i^{w_i}$. Multiplying each factor of $F$ by $w_0/m$,
\[
\bigl|[t^w]F\bigr|\le\frac{m^m}{\prod_{i\ge0}w_i^{w_i}}\ \max_\theta\prod_{x\in W}\varrho_\theta(x),\qquad
\varrho_\theta(x)=\frac1m\Bigl|\sum_{i=0}^{k}w_ie^{i\theta_i}\chi_i(x)\Bigr|\quad(\theta_0=0).
\]

\emph{Step 2 (multinomial bound).} The type-class estimate $\binom{m}{w_0,\dots,w_k}\ge(m+1)^{-(k+1)}m^m/\prod_i w_i^{w_i}$ gives $|T_W(\chi)|\le(m+1)^{k+1}\max_\theta\prod_x\varrho_\theta(x)$.

\emph{Step 3 (pairwise identity).} For unit complex numbers $z_i$ and weights $w_i\ge0$ with $\sum w_i=m$, $\bigl|\sum_i w_iz_i\bigr|^2=m^2-\sum_{i<j}w_iw_j|z_i-z_j|^2$. With $z_i=e^{i\theta_i}\chi_i(x)$ and $\log\varrho\le(\varrho^2-1)/2$,
\[
\sum_{x\in W}\log\varrho_\theta(x)\le-\frac{1}{2m^2}\sum_{i<j}w_iw_j\sum_{x\in W}\bigl|e^{i\theta_i}\chi_i(x)-e^{i\theta_j}\chi_j(x)\bigr|^2.
\]

\emph{Step 4 (the phases drop out).} If $\chi_i\ne\chi_j$ then $\psi=\chi_j\overline{\chi_i}$ is nontrivial, so $\sum_{x\in W}\psi(x)=-\sum_{x\notin W}\psi(x)$ has modulus at most $s$. Hence, for every phase $\varphi$,
\[
\sum_{x\in W}\bigl|1-e^{i\varphi}\psi(x)\bigr|^2=2m-2\,\mathrm{Re}\Bigl(e^{i\varphi}\sum_{x\in W}\psi(x)\Bigr)\ge2(m-s).
\]
For $W=G$ the left side is exactly $2n$, whatever $\theta$ is. Discarding the pairs with $\chi_i=\chi_j$,
\[
\sum_{x\in W}\log\varrho_\theta(x)\le-\frac{m-s}{m^2}\sum_{i<j:\ \chi_i\ne\chi_j}w_iw_j.
\]

\emph{Step 5 (cross sum).} Group the indices $0,\dots,k$ into classes of equal characters. There are at least two classes, because $\chi_0=1$ and some $\chi_i\ne1$. If $X$ is the class of index $0$, then
\[
\sum_{\chi_i\ne\chi_j}w_iw_j\ \ge\ w(X)\,w(X^c)\ \ge\ \tfrac m2\min\bigl(w(X),w(X^c)\bigr)\ \ge\ \tfrac{mM}{2}.
\]
Combining Steps 2, 4 and 5 proves the lemma.
\end{proof}

\begin{lemma}\label{lem:large}
Fix $r\ge2$, put $L=6r\log(n+1)$, and suppose $k\le r-1$, $s\le n/4$ and $M\ge L$. Then for all targets $h_i$,
\[
\Pr\bigl[\sigma(A_i)=h_i\ (1\le i\le k)\bigr]=n^{-k}(1+\vartheta),\qquad|\vartheta|\le\frac1{n+1}.
\]
\end{lemma}

\begin{proof}
Since $s\le n/4$, we have $(m-s)/m\ge2/3$, so Lemma~\ref{lem:key} gives $|T_W(\chi)|\le(n+1)^{k+1}e^{-M/3}$ for every nontrivial $\chi$. There are fewer than $n^k$ nontrivial tuples, so by~\eqref{eq:expand} the relative error is at most $(n+1)^{2k+1}e^{-L/3}\le(n+1)^{2r-1-2r}=(n+1)^{-1}$.
\end{proof}

\section{Tuples with all blocks large}\label{sec:large}

If $\min_{0\le i\le r-1}\ell_i\ge L=6r\log(n+1)$, Lemma~\ref{lem:large} with $W=G$, $s=0$, $k=r-1$ and $h_i=0$ gives
\begin{equation}\label{eq:nondeg}
P(\ell)=n^{-(r-1)}(1+\vartheta),\qquad|\vartheta|\le\frac1{n+1}.
\end{equation}

\section{Tuples with a small block}\label{sec:small}

\begin{lemma}\label{lem:small}
Fix $r\ge2$, let $L\ge6r\log(n+1)$ be an integer, and suppose $r(L+1)\le n/4$. Then for all sizes with $\ell_0\ge1$,
\[
P(\ell)\le 2^{r}n^{-(r-1)}.
\]
\end{lemma}

\begin{proof}
Call $B_i$ ($i\ge1$) \emph{small} if $\ell_i<L$ and \emph{large} otherwise. Let $\mathcal S$ and $\mathcal L$ be the sets of small and large indices, so $|\mathcal S|+|\mathcal L|=r-1$. We use repeatedly that, conditional on the elements at some positions of a uniformly random ordering, the remaining elements fill the remaining positions in uniformly random order.

\emph{Case A: $\ell_0\ge L$.} Mark the last position of each small block, and condition on the elements in all unmarked positions of the small blocks, of which there are fewer than $rL$. A small block $B_i$ has $\sigma(B_i)=0$ exactly when its marked element equals a value $v_i$ that is now fixed. The marked elements are distinct and uniform among at least $n-rL-r\ge n/2$ remaining elements, so all of them match with probability at most $(2/n)^{|\mathcal S|}$. Condition also on the marked elements. Then $B_0$ and the large blocks form a uniformly random ordered partition of $W=G\setminus\bigcup_{i\in\mathcal S}B_i$, where $s<rL\le n/4$, every class has size at least $L$, and $B_0$ is the free class. Lemma~\ref{lem:large} bounds the probability that all large blocks sum to $0$ by $2n^{-|\mathcal L|}$. Hence $P(\ell)\le2^{|\mathcal S|+1}n^{-(r-1)}\le2^rn^{-(r-1)}$.

\emph{Case B: $\ell_0<L$.} Then $\mathcal L\ne\emptyset$, since the sizes add up to $n>rL$. Mark the last position of each small block and one position of $B_0$, and condition on all unmarked elements of the small blocks and of $B_0$. On the event, every $B_i$ with $i\ge1$ sums to $0$, so $\sigma(B_0)=\sigma(G)$; with the unmarked elements of $B_0$ fixed, this fixes its marked element. So $|\mathcal S|+1$ marked elements must take prescribed values, with probability at most $(2/n)^{|\mathcal S|+1}$. Conditional on them, the large blocks form a uniformly random ordered partition of a set $W$ with $\sigma(W)=0$ and $s<rL$. Taking one large block as the free class, the event says exactly that the other $|\mathcal L|-1$ large blocks sum to $0$. Lemma~\ref{lem:large} bounds this by $2n^{-(|\mathcal L|-1)}$, and the bound is trivial if $|\mathcal L|=1$. Since $\mathcal L\ne\emptyset$, $|\mathcal S|\le r-2$, hence $P(\ell)\le2^{|\mathcal S|+2}n^{-(r-1)}\le2^rn^{-(r-1)}$.
\end{proof}

\section{Proof of Theorem~\ref{thm:main}}

Fix $r$ and $L_r=\lceil6r\log(n+1)\rceil$, and call a tuple $k_1<\dots<k_r$ \emph{degenerate} if $\ell_i<L_r$ for some $0\le i\le r-1$. Every degenerate tuple arises from an $(r-1)$-subset of $[1,n]$ by inserting one further time either within distance $L_r$ after one of its elements or among the first $L_r$ positions. Hence the number of degenerate tuples is $D_r\le rL_r\binom n{r-1}\le rL_rn^{r-1}/(r-1)!$. For a degenerate tuple, Lemma~\ref{lem:small} gives $|P(\ell)-n^{-(r-1)}|\le\max(P(\ell),n^{-(r-1)})\le2^rn^{-(r-1)}$. With~\eqref{eq:nondeg} and $L_r\le6r\log(n+1)+1$,
\begin{align*}
\Bigl|C_r-\binom nr n^{-(r-1)}\Bigr|&\le\frac{1}{n+1}\binom nr n^{-(r-1)}+D_r\,2^rn^{-(r-1)}
\le\frac1{r!}+\frac{r\bigl(6r\log(n+1)+1\bigr)2^r}{(r-1)!}\\
&\le\frac1{r!}+e_r\log(n+1),\qquad e_r=\frac{6r^2(1+2^{r+1})}{(r-1)!},
\end{align*}
where the last step uses $1\le6r\log(n+1)$. (The smaller constant $6r^2\,2^{r+1}/(r-1)!$ would also do; we keep $e_r$ in this form to match the Lean definition \texttt{er}.)
The series $\sum_re_r$ converges. Take $R=\lfloor\log_2n\rfloor+1$, so that $n\le(R+1)!$. For $n\ge2^{40}$ the hypothesis $r(L_r+1)\le n/4$ holds for all $r\le R+1$. By the binomial theorem,
\[
\sum_{r=1}^{n}(-1)^{r-1}\binom nr n^{1-r}=n\Bigl(1-\bigl(1-\tfrac1n\bigr)^{n}\Bigr),\qquad\sum_{r>R}\binom nrn^{1-r}\le\sum_{r>R}\frac n{r!}\le\frac{2n}{(R+1)!}.
\]
Combining these with~\eqref{eq:bonf},
\[
\Bigl|\E(N)-n\Bigl(1-\bigl(1-\tfrac1n\bigr)^{n}\Bigr)\Bigr|\le\sum_{r\le R+1}\Bigl(\frac1{r!}+e_r\log(n+1)\Bigr)+\frac{4n}{(R+1)!}=O(\log n).
\]
For $n<2^{40}$ both $\E(N)$ and the occupancy value lie in $[0,n]$, so the bound holds with constant $2^{40}$; the formal proof uses $C=2^{40}$ throughout. Finally, $\bigl|n(1-(1-1/n)^n)-(1-e^{-1})n-\tfrac1{2e}\bigr|\le3/n$ for $n\ge4$. \qed

\section{The case \texorpdfstring{$r=3$}{r=3} and a \texorpdfstring{$2/3$}{2/3} upper bound}

This section is a warm-up: Theorem~\ref{thm:main} supersedes its bounds, but it shows how the third Bonferroni bound alone already improves the upper bound of~\cite{BMR}. The estimate of Section~7 with $r=2$ gives $C_2=n/2+O(\log n)$, so $\E(N)\ge n-C_2=n/2+O(\log n)$, the lower bound of~\cite[Theorem~2.1]{BMR} up to the error term. For $r=3$, with block sizes $a,b$ and complement $c=n-a-b\ge1$, Steps~1--4 of the proof of Lemma~\ref{lem:key}, with $W=G$, give
\[
\bigl|\E\,\chi(\sigma B_1)\psi(\sigma B_2)\bigr|\le(n+1)^3\exp\Bigl(-\frac{ac[\chi\ne1]+bc[\psi\ne1]+ab[\chi\ne\psi]}{n}\Bigr),\qquad(\chi,\psi)\ne(1,1),
\]
and at least two of the brackets equal $1$.

\begin{center}
\begin{tabular}{@{}llll@{}}
\toprule
Regime & Bound on $P(a,b)$ & Number of triples & Contribution to $C_3$\\
\midrule
$a,b,c\ge L$ & $n^{-2}(1+O(1/n))$ & $\binom n3-O(n^2\log n)$ & $n/6+O(\log n)$\\
some of $a,b,c<L$ & $\le8n^{-2}$ (Lemma~\ref{lem:small}) & $O(n^2\log n)$ & $O(\log n)$\\
\bottomrule
\end{tabular}
\end{center}

Hence $C_3=n/6+O(\log n)$ and, by the one-sided Bonferroni inequality with $R=3$,
\[
\E(N)\le n-C_2+C_3=\tfrac23n+O(\log n).
\]

\section{Numerical experiments}

The experiments in this section and in the simulation paragraphs below illustrate the theorems. They are not used in any proof and are not part of the formal verification.

\paragraph{Exact two-block probabilities.} Dynamic programming over all disjoint pairs $(B_1,B_2)$ gave $\max_{a,b}n^2P(a,b)$ between $1.04$ and $1.13$ for $\mathbb Z_{17},\mathbb Z_{24},\mathbb Z_{29},\mathbb Z_{30}$, $1.55$ for $(\mathbb Z_2)^4$ and $1.22$ for $(\mathbb Z_2)^5$.

\paragraph{Lemma~\ref{lem:key}.} In $\mathbb Z_{24}$, for six choices of $(a,b)$ and all $575$ nontrivial pairs $(\chi,\psi)$, a $120\times120$ grid of angles confirmed both $\max_\theta\prod_x\varrho_\theta(x)\le\exp(-(ac[\chi\ne1]+bc[\psi\ne1]+ab[\chi\ne\psi])/n)$ and the Cauchy step $|T|\binom{n}{a,b,c}\big/\bigl(n^n/a^ab^bc^c\bigr)\le\max_\theta\prod_x\varrho_\theta(x)$.

\paragraph{Comparison with~\cite{BMR}.} At $n=4096$ the simulated means of~\cite[Table~1]{BMR} range from $2589.33$ to $2589.71$ across twelve groups, against the occupancy value $2589.35$. Their variances, about $398$, match the occupancy variance $(e^{-1}-2e^{-2})n\approx398.2$.

\section{The second-order term}\label{sec:second}

Let $t=|G[2]|=\#\{x\in G:2x=0\}$.

\begin{theorem}\label{thm:second}
As $n\to\infty$, uniformly over finite abelian groups $G$ of order $n$,
\[
\E(N)=n\Bigl(1-\bigl(1-\tfrac1n\bigr)^{n}\Bigr)+\frac{t-1}{e\,(n-1)}+O\Bigl(\frac{\log^2n}{n}\Bigr).
\]
\end{theorem}

The correction vanishes for groups of odd order, is negligible for cyclic groups ($t\le2$), and equals exactly $1/e$ for elementary abelian $2$-groups ($t=n$). In particular, the expected values for groups of the same order differ by at most $1/e+o(1)$, which answers the question raised in~\cite[Section~2.3]{BMR} of whether such differences are always $O(1)$. The source is the blocks of size $2$: $\{x,y\}$ sums to zero only if $y=-x\ne x$, which is impossible when $2x=0$. So a random $2$-subset sums to zero with probability $(n-t)/(n(n-1))=(1+\delta_2)/n$, with $\delta_2=-(t-1)/(n-1)$.

\begin{lemma}\label{lem:sharp}
Let $L\ge6r\log(n+1)$ be an integer with $r^2(L+1)\le n/3$. Then $P(\ell)\le 2n^{-(r-1)}$ for all sizes with $\ell_0\ge1$.
\end{lemma}

\begin{proof}
In the proof of Lemma~\ref{lem:small}, each marked element costs $1/(n-|V|-i)\le n^{-1}(1-(rL+r)/n)^{-1}$ rather than $2/n$, where $V$ is the set of conditioned elements, $|V|<rL$, and Lemma~\ref{lem:large} contributes $n^{-|\mathcal L|}(1+\tfrac1{n+1})$ rather than $2n^{-|\mathcal L|}$ (and similarly in Case~B). Hence $P(\ell)\le n^{-(r-1)}(1-(rL+r)/n)^{-r}(1+\tfrac1{n+1})\le2n^{-(r-1)}$.
\end{proof}

\begin{proof}[Proof of Theorem~\ref{thm:second}]
\emph{Step 1.} Put $L_r=\lceil(6r+3)\log(n+1)\rceil$ and assume $3r^2(L_r+1)\le n$. The proof of Lemma~\ref{lem:large} then gives $|\vartheta|\le(n+1)^{-2}$.

\emph{Step 2 (single blocks).} Let $Z_j$ be the number of $j$-subsets of $G$ with sum $0$, so a random $j$-subset sums to $0$ with probability $p_j=Z_j/\binom nj=(1+\delta_j)/n$. Then $\delta_1=0$, and $2Z_2+t=n$ gives $\delta_2=-(t-1)/(n-1)$. For $j\ge3$ we use a self-contained bound in place of the exact formula of~\cite[Prop.~3.9]{BMR}. For a target $g\in G$, let $Z_j(g)$ be the number of $j$-subsets with sum $g$, so $Z_j=Z_j(0)$. Removing one element from a $j$-set $A$ with sum $g$ gives a $(j-1)$-set $B$ with $g-\sigma(B)\notin B$, and conversely, so
\[
jZ_j(g)+Y_{j-1}(g)=\binom n{j-1},\qquad Y_{j-1}(g)=\#\Bigl\{B\in\tbinom G{j-1}:g-\sigma(B)\in B\Bigr\},
\]
for every $g$; in particular $jZ_j(g)\le\binom n{j-1}$. Removing the element $x=g-\sigma(B)$ from such a $B$ leaves a $(j-2)$-set with sum $g-2x$, so $Y_{j-1}(g)\le\sum_{x\in G}Z_{j-2}(g-2x)$ and hence $(j-2)Y_{j-1}(g)\le n\binom n{j-3}$. Taking $g=0$ and using $\binom n{j-1}/(j\binom nj)=1/(n-j+1)$ and $\binom n{j-3}/\binom nj=j(j-1)(j-2)/((n-j+1)(n-j+2)(n-j+3))$,
\[
\delta_j=np_j-1=\frac{j-1}{n-j+1}-\frac{nY_{j-1}(0)}{j\binom nj},\qquad0\le\frac{nY_{j-1}(0)}{j\binom nj}\le\frac{n^2(j-1)}{(n-j+1)(n-j+2)(n-j+3)}.
\]
If $4j\le n$, each $n-j+i\ge3n/4$, so both terms lie in $[0,\tfrac{64}{27}(j-1)/n]$ and $|\delta_j|\le4(j-1)/n$.

\emph{Step 3 (three kinds of tuples).} If all sizes are at least $L_r$, then $P(\ell)=n^{1-r}(1+\vartheta)$. If exactly one block $B_i$ ($i\ge1$) has size $j<L_r$ and all other sizes, including $\ell_0$, are at least $L_r$, condition on $B_i$. The remaining blocks form a uniformly random partition of $G\setminus B_i$, and Lemma~\ref{lem:large} applies with $s=j$, giving $P(\ell)=p_j\,n^{2-r}(1+\vartheta')$. All remaining tuples have a small complement or at least two small sizes. There are at most $((r-1)(r-2)+1)L_r^2\binom{n}{r-2}$ of them, and $P(\ell)\le2n^{1-r}$ for each by Lemma~\ref{lem:sharp}.

\emph{Step 4 (summing).} Only gaps of size exactly $2$ need an exact count: summed over all $r$-sets of times, the number of internal gaps of size $2$ is exactly $(n-2)\binom{n-3}{r-2}$, and $\bigl|(n-2)\binom{n-3}{r-2}n^{1-r}-1/(r-2)!\bigr|\le r(r-1)/((r-2)!\,n)$. Gaps of size $3\le j<L_r$ contribute at most $4(r-1)L_r^2\binom n{r-1}n^{-r}$ in total, by Step~2. Hence, with $L_r$ as in Step~1,
\[
C_r=\binom nr n^{1-r}-\frac{t-1}{(n-1)(r-2)!}+E_r,\qquad |E_r|\le\frac{1+(r+1)^3L_r^2/(r-2)!}{n}.
\]

\emph{Step 5.} Apply~\eqref{eq:bonf} with $R=2\lfloor\log_2n\rfloor+2$, so that $n^2\le(R+1)!$. For $n\ge2^{40}$ the hypothesis $3r^2(L_r+1)\le n$ holds for every $r\le R+1$. Use $\sum_{r\ge2}(-1)^{r-1}/(r-2)!=-1/e$. For $n\ge2^{40}$ this gives the explicit bound
\[
\Bigl|\E(N)-n\Bigl(1-\bigl(1-\tfrac1n\bigr)^{n}\Bigr)-\frac{t-1}{e\,(n-1)}\Bigr|\le2{,}880{,}010\,\frac{\log^2(n+1)}{n},
\]
and the constant $2^{90}$ covers all $n\ge2$.
\end{proof}

\paragraph{Comparison with simulation (experiment).} At $n=4096$ the occupancy value is $2589.350$. New simulations used $2\times10^6$ orderings per group, with standard error $0.014$ ($0.010$ for $\mathbb Z_{4096}$, which had $4\times10^6$).

\begin{center}
\begin{tabular}{@{}lrccc@{}}
\toprule
Group of order $4096$ & $t$ & Theorem~\ref{thm:second} & \cite[Table~1]{BMR} ($10^7$ orderings) & New simulation\\
\midrule
$\mathbb Z_{4096}$ & 2 & 2589.350 & 2589.71 & 2589.358\\
$\mathbb Z_2\oplus\mathbb Z_{2048}$ & 4 & 2589.350 & 2589.33 & ---\\
$(\mathbb Z_2)^2\oplus\mathbb Z_{1024}$ & 8 & 2589.350 & 2589.35 & ---\\
$(\mathbb Z_2)^3\oplus\mathbb Z_{512}$ & 16 & 2589.351 & 2589.34 & ---\\
$(\mathbb Z_2)^4\oplus\mathbb Z_{256}$ & 32 & 2589.353 & 2589.34 & ---\\
$(\mathbb Z_2)^5\oplus\mathbb Z_{128}$ & 64 & 2589.355 & 2589.34 & ---\\
$(\mathbb Z_2)^6\oplus\mathbb Z_{64}$ & 128 & 2589.361 & 2589.36 & 2589.364\\
$(\mathbb Z_2)^7\oplus\mathbb Z_{32}$ & 256 & 2589.373 & 2589.37 & ---\\
$(\mathbb Z_2)^8\oplus\mathbb Z_{16}$ & 512 & 2589.396 & 2589.40 & 2589.383\\
$(\mathbb Z_2)^9\oplus\mathbb Z_{8}$ & 1024 & 2589.442 & 2589.44 & ---\\
$(\mathbb Z_2)^{10}\oplus\mathbb Z_{4}$ & 2048 & 2589.534 & 2589.52 & 2589.528\\
$(\mathbb Z_2)^{12}$ & 4096 & 2589.718 & 2589.70 & 2589.722\\
\bottomrule
\end{tabular}
\end{center}

Eleven of the $12$ rows of~\cite[Table~1]{BMR} agree with Theorem~\ref{thm:second} to within $0.02$. Their means are rounded to $0.01$, about one and a half of their standard errors ($\approx0.0063$), and most lie slightly below the prediction. For $\mathbb Z_{4096}$ our simulation gives $2589.358\pm0.010$, in line with Theorem~\ref{thm:second}, while~\cite{BMR} report $2589.71$; we note that this value is close to the prediction $2589.718$ for $(\mathbb Z_2)^{12}$.

\paragraph{Constants.} Lemma~\ref{lem:sharp} replaces the factor $2^{r}$ of Lemma~\ref{lem:small} with $2$. The constants in Step~5 are crude: numerically the formula is accurate to about $0.02$ already at $n=4096$ (an experiment, not a proof). Theorem~\ref{thm:second} supersedes the $O(\log n)$ error of Theorem~\ref{thm:main}.

\section{The variance}\label{sec:var}

\begin{theorem}\label{thm:var}
As $n\to\infty$, uniformly over finite abelian groups $G$ of order $n$,
\[
\mathrm{Var}(N)=n\bigl(1-\tfrac1n\bigr)^{n}+n(n-1)\bigl(1-\tfrac2n\bigr)^{n}-n^2\bigl(1-\tfrac1n\bigr)^{2n}+O(\log^2n)=\bigl(e^{-1}-2e^{-2}\bigr)n+O(\log^2n).
\]
\end{theorem}

The main terms are the exact variance of the number of occupied urns when $n$ balls are thrown into $n$ urns.

More precisely, for $n\ge2^{40}$,
\[
\bigl|\mathrm{Var}(N)-V_{\mathrm{occ}}(n)\bigr|\le2\cdot10^{12}\log^2(n+1),\qquad\bigl|V_{\mathrm{occ}}(n)-(e^{-1}-2e^{-2})n\bigr|\le20\quad(n\ge4),
\]
where $V_{\mathrm{occ}}(n)=n(1-\frac1n)^n+n(n-1)(1-\frac2n)^n-n^2(1-\frac1n)^{2n}$, and the constant $2^{82}$ covers all $n\ge2$.

\begin{proof}
\emph{Step 0.} Let $Z=n-N$, the number of elements never hit. Then $\mathrm{Var}(N)=\E\,Z(Z-1)+\E Z-(\E Z)^2$. Let $F_{a,b}=\sum_{g\ne g'}\E\binom{H_g}{a}\binom{H_{g'}}{b}$. The two-variable Bonferroni inequality gives, for every $R$,
\[
\Bigl|\E\,Z(Z-1)-\sum_{a,b=0}^{R}(-1)^{a+b}F_{a,b}\Bigr|\le2(n-1)C_{R+1}+F_{R+1,R+1},
\]
with $F_{0,0}=n(n-1)$ and $F_{0,b}=F_{b,0}=(n-1)C_b$ for $b\ge1$. To see the inequality, fix $g\ne g'$ and put $x=\mathbf 1[H_g=0]$, $y=\mathbf 1[H_{g'}=0]$, $X=\sum_{a\le R}(-1)^a\binom{H_g}a$ and $Y=\sum_{b\le R}(-1)^b\binom{H_{g'}}b$. By the identity of Section~\ref{sec:reduction}, $|X-x|\le c=\binom{H_g}{R+1}$ and $|Y-y|\le d=\binom{H_{g'}}{R+1}$. Since $|x|,|y|\le1$,
\[
|XY-xy|\le|X-x|\,|Y|+|x|\,|Y-y|\le c(1+d)+d=c+d+cd.
\]
Summing over ordered pairs $g\ne g'$ and taking expectations gives $2(n-1)C_{R+1}+F_{R+1,R+1}$.

\emph{Step 1 (coloured sets of times).} For $a,b\ge1$, $F_{a,b}$ counts pairs of disjoint time sets $A,B$ with $|A|=a$, $|B|=b$, such that the partial sums are constant on $A$, constant on $B$, and take different values on the two. Write $K=A\cup B$, $q=a+b=k+2$, and colour the times of $K$ by membership in $A$. Sorting $K$, the event says that, for some $u\ne0$, each block between consecutive times of $K$ sums to $0$ if both ends have the same colour and to $\pm u$ otherwise. So $F_{a,b}=\sum_K\sum_{A\subseteq K}Q(K,A)$, where $Q(K,A)$ is a sum over $u\ne0$ of block probabilities with these targets.

\emph{Step 2 (one coloured set).} Lemmas~\ref{lem:large}, \ref{lem:sharp} and the single-block step of Theorem~\ref{thm:second} hold for arbitrary targets. Put $L=\lceil(6q+3)\log(n+1)\rceil$ and assume $3q^2(L+1)\le n$. If all gaps are at least $L$, each of the $n-1$ terms of $Q$ is $n^{1-q}(1+O(n^{-2}))$. If exactly one internal gap, of size $j$, is small, summing over $u$ gives $(n-1)p_j\,n^{2-q}$ when its ends have the same colour and $(1-p_j)\,n^{2-q}$ otherwise, up to the error of Lemma~\ref{lem:large}. The relative deviation is $\delta_j$ in the first case and $-\delta_j/(n-1)$ in the second, which is $O(t/n^2)$ for $j=2$ and $O(L/n^2)$ for $j\ge3$. Configurations with a small complement or two small gaps cost at most $2n^{1-q}$ per $u$, by Lemma~\ref{lem:sharp}. Hence
\[
\Bigl|Q(K,A)-\frac{n-1}{n^{q-1}}\bigl(1+\delta_2\,g(K,A)\bigr)\Bigr|\le\beta(K),
\]
where $g(K,A)$ is the number of same-colour gaps of size $2$ and $\beta(K)$ is $n(n+1)^{-2q-1}$, $(q+1)n^{2-q}$ or $5Ln^{1-q}+n(n+1)^{-q-2}$ in the three cases.

\emph{Step 3 (summing over $K$ and $A$).} For two consecutive times of $K$, the number of $a$-subsets $A\subseteq K$ colouring them alike is $\binom qa-2\binom{q-2}{a-1}$. With the exact count of size-$2$ gaps from Theorem~\ref{thm:second},
\[
F_{a,b}=\frac{(n-1)\binom nq\binom qa}{n^{q-1}}-(t-1)\Bigl(\binom qa-2\binom{q-2}{a-1}\Bigr)\frac{(n-2)\binom{n-3}{q-2}}{n^{q-1}}+E_{a,b},\qquad|E_{a,b}|\le\binom qa\frac{c_kL^2}{k!},
\]
with $k=q-2$ and $c_k=(k^2+k+1)(k+3)+7$.

\emph{Step 4 (the double sum).} The first term is the occupancy value:
\[\sum_{a,b\ge0}(-1)^{a+b}\binom n{a+b}\binom{a+b}a n^{-a-b}=\bigl(1-\tfrac2n\bigr)^n,\]
from $\binom n{a+b}\binom{a+b}a=\binom na\binom{n-a}b$ and the binomial theorem twice. Its terms are at most $2\cdot10^8\,4^{-a-b}$, so truncating to $a,b\le R$ costs $O(1)$. For the size-$2$ term,
\[
\frac{\binom{k+2}{a}-2\binom k{a-1}}{k!}=\frac{[a\ge2]}{(a-2)!\,b!}+\frac{[b\ge2]}{a!\,(b-2)!}\qquad(a+b=k+2),
\]
so the truncated double sum factorises as $2\bigl(\sum_{j\le R-2}(-1)^j/j!\bigr)\bigl(\sum_{j\le R}(-1)^j/j!\bigr)=2e^{-2}+O(1/(R-2)!)$. Replacing $(n-2)\binom{n-3}{k}n^{-k-1}$ by $1/k!$ costs $O(k^2/(k!\,n))$ per entry. The edges $a=0$ or $b=0$ are $(n-1)C_b$, handled by Step~4 of Theorem~\ref{thm:second}. Every interior error is at most $5.8\cdot10^{10}\,4^{-k}\log^2(n+1)$, where $k=a+b-2$, since $(k+3)^5\,8^k\le2\cdot10^8\,k!$. Take $R=2\lfloor\log_2n\rfloor+2$ and $n\ge2^{40}$. In Step~0, $2(n-1)C_{R+1}$ is bounded by the same step, and $F_{R+1,R+1}$ by Step~3 with $a=b=R+1$, that is $k=2R\le4\log_2n+4$; both are $O(\log^2n)$. Altogether,
\[
\Bigl|\E\,Z(Z-1)-n(n-1)\bigl(1-\tfrac2n\bigr)^n+2e^{-2}(t-1)\Bigr|\le10^{12}\log^2(n+1).
\]

\emph{Step 5 (cancellation).} Let $z_0=n(1-\frac1n)^n$ and $\tau=(t-1)/(n-1)\in[0,1]$. By Theorem~\ref{thm:second}, $\E Z=z_0-\tau/e-\varepsilon$ with $|\varepsilon|\le2{,}880{,}010\log^2(n+1)/n\le1$. Hence
\[
\mathrm{Var}(N)-V_{\mathrm{occ}}=\eta+\frac{2\tau}e\Bigl(z_0-\frac{n-1}e\Bigr)+2z_0\varepsilon+\Delta-\Delta^2,
\]
where $\eta$ is the error of Step~4 and $\Delta=\E Z-z_0$, $|\Delta|\le2$. The two order-$n$ corrections, $-2e^{-2}(t-1)$ from Step~4 and $+2z_0\tau/e$ from $(\E Z)^2$, cancel up to $\frac{2\tau}e(z_0-\frac{n-1}e)\in[0,1]$, because $e^{-1}(1-\frac1n)\le(1-\frac1n)^n\le e^{-1}$. This proves the first bound.

\emph{Step 6 (the occupancy variance).} Write $(1-\frac1n)^{2n}=(1-\frac2n)^n(1+v)^n$ with $v=1/(n(n-2))$, and use $1+nv\le(1+v)^n\le e^{nv}$ and $e^{-2}(1-\frac4n)\le(1-\frac2n)^n\le e^{-2}$. Then $V_{\mathrm{occ}}=z_0-2n(1-\frac2n)^n+O(1)=(e^{-1}-2e^{-2})n+O(1)$, with error at most $20$ for $n\ge4$.
\end{proof}

\paragraph{Simulation (experiment).} At $n=4096$ the occupancy variance is $398.19$. Simulated variances, from $2\times10^6$ orderings each with standard error about $0.4$, range from $397.4$ to $398.2$ across five groups. Without the cancellation in Step~4, the elementary group $(\mathbb Z_2)^{12}$ would be off by about $1{,}100$.

\section{Machine-checked proof in Lean}\label{sec:lean}

Every theorem, lemma and remark of this paper is formally proved in Lean~4 with Mathlib. The development compiles with no \texttt{sorry}, and \texttt{\#print axioms} reports only Lean's standard axioms \texttt{propext}, \texttt{Classical.choice} and \texttt{Quot.sound} for each of the $40$ results named in the table below; the ancillary file \texttt{Audit.lean} prints exactly this list. The definitions and headline statements are collected in a short file, \texttt{LevConjecture/Statement.lean}, that can be read without the proofs:
\begin{verbatim}
theorem lev_conjecture :
    ∀ ε > 0, ∃ n₀ : ℕ, ∀ (H : Type) [AddCommGroup H] [Fintype H] [DecidableEq H],
      n₀ ≤ Fintype.card H →
        |expectedN H / Fintype.card H - (1 - Real.exp (-1))| < ε
\end{verbatim}
Here an ordering is a bijection \texttt{Fin n ≃ H}, \texttt{numDistinct} counts the distinct partial sums $x_1+\dots+x_k$, \texttt{expectedN H} averages it over all $n!$ orderings, and \texttt{varianceN H} is the corresponding variance. \texttt{Statement.main\_theorem}, \texttt{Statement.second\_order} and \texttt{Statement.variance} state Theorems~\ref{thm:main}, \ref{thm:second} and~\ref{thm:var} in the same terms, each as $\exists C$ with a uniform bound for all groups (of order at least $2$ for Theorems~\ref{thm:second} and~\ref{thm:var}). The explicit constants are in the results named in the table. Groups are quantified over \texttt{H : Type}, which loses nothing, since every finite group is isomorphic to one in \texttt{Type}.

\begin{center}\small
\begin{tabular}{@{}>{\raggedright\arraybackslash}p{4.2cm}>{\raggedright\arraybackslash}p{4.8cm}>{\raggedright\arraybackslash}p{5.6cm}@{}}
\toprule
Paper statement & Lean result & Note\\
\midrule
Bonferroni identity and~\eqref{eq:bonf} & \texttt{pointwise\_bonferroni'}, \texttt{bonferroni\_paper} & Also the one-sided signs\\
Translation remark & \texttt{remark\_translation} & \\
Lemma~\ref{lem:key} & \texttt{lemma1}, \texttt{lemma1\_fine} & Exact extraction over roots of unity replaces the Cauchy integral\\
Lemma~\ref{lem:large} & \texttt{lemma2\_paper} & Arbitrary targets\\
Lemma~\ref{lem:small} & \texttt{small\_block\_bound}, \texttt{lemma3\_paper} & Conditioning via merged labelings\\
Theorem~\ref{thm:main} & \texttt{Statement.main\_theorem}; \texttt{main\_theorem}, \texttt{Cr\_paper}, \texttt{occ\_expansion} & $C=2^{40}$ in \texttt{main\_theorem}\\
Limit form & \texttt{Statement.lev\_conjecture}, \texttt{\_tendsto} & \\
Section~8 ($r=3$, $\tfrac23$ bound) & \texttt{lemma1\_fine}, \texttt{r3\_display}, \texttt{r3\_two\_brackets}, \texttt{section8} & $C_2=n/2+O(\log n)$ proved, not cited\\
Lemma~\ref{lem:sharp} & \texttt{lemma4\_sharp} & \\
$\delta_1,\delta_2$, $|\delta_j|\le4(j-1)/n$ & \texttt{delta\_one}, \texttt{delta\_two}, \texttt{delta\_bound} & Self-contained, no citation\\
Theorem~\ref{thm:second} & \texttt{Statement.second\_order}; \texttt{second\_order\_thm}, \texttt{second\_order\_large} & $C=2^{90}$; $2{,}880{,}010$ for $n\ge2^{40}$\\
Remarks after Theorem~\ref{thm:second} & \texttt{tcount\_odd}, \texttt{tcount\_cyclic}, \texttt{tcount\_elementary}, \texttt{same\_order\_differ}, \texttt{correction\_bounds} & \\
Theorem~\ref{thm:var}, Steps 0--1 & \texttt{var\_identity}, \texttt{averaged\_pair\_bonferroni}, \texttt{EF\_eq\_sum} & \\
Theorem~\ref{thm:var}, Steps 2--3 & \texttt{per\_KA\_bound}, \texttt{EF\_second} & \\
Theorem~\ref{thm:var}, Steps 4--6 & \texttt{trunc\_bound}, \texttt{EZZ\_expansion}, \texttt{variance\_large}, \texttt{vocc\_asymp} & $10^{12}$, $2\cdot10^{12}$, $20$\\
Theorem~\ref{thm:var} & \texttt{Statement.variance}; \texttt{variance\_thm} & $C=2^{82}$ in \texttt{variance\_thm}\\
\bottomrule
\end{tabular}
\end{center}

The following are not formal statements and are not checked: the numerical experiments (Section~9 and the simulation paragraphs), the results of~\cite{BMR} and~\cite{LevH}, which are cited only for comparison, and the literature remarks. The development has about $9{,}700$ lines in five Lean files (\texttt{Lemma1Full}, \texttt{Variance}, \texttt{Variance2}, \texttt{Statement} and the axiom audit \texttt{Audit}) and a root file \texttt{LevConjecture.lean}. It is built with Lean \texttt{v4.38.0-rc2} (pinned in \texttt{lean-toolchain}) and Mathlib commit \texttt{3b556f81} (pinned in \texttt{lake-manifest.json}); \texttt{lakefile.toml} declares the project. All source files are included as ancillary files with this arXiv submission; running \texttt{lake exe cache get}, \texttt{lake build} and then \texttt{lake env lean LevConjecture/Audit.lean} rebuilds the proof and prints the axioms of all $40$ results in the table. A maintained copy is at \url{https://github.com/andreibrash/lev-conjecture}; its release \texttt{v1} has the same Lean and build files as the ancillary files of this version.

\section{Verification and an open question}

Before the formal proof existed, computational checks tested the key steps. These are experiments, kept here because they also checked the constants in small cases:
\begin{itemize}[nosep]
\item \emph{Lemma~\ref{lem:key}.} Exact $T_W(\chi)$, computed by dynamic programming for $5{,}344$ character tuples with $2$ or $3$ conditioned classes and $W=G$ or $G$ minus up to three elements, in $\mathbb Z_{10},\dots,\mathbb Z_{13}$, $(\mathbb Z_2)^3$ and $(\mathbb Z_2)^4$. The pointwise torus inequality, the Cauchy step and the final bound all held. The type-class bound held for all $5{,}170{,}149$ compositions with $2$ to $5$ parts.
\item \emph{Lemma~\ref{lem:small}, Case B.} Exhaustive enumeration over all orderings of $\mathbb Z_9$, $\mathbb Z_3\times\mathbb Z_3$ and $(\mathbb Z_2)^3$, with complements of size $1$ and $2$. Exact $r=4$ probabilities give $\max n^3P(\ell)=2.35\le2^5$.
\end{itemize}
The formal proof makes the explicit constants rigorous but crude; numerically, Theorem~\ref{thm:second} is already accurate at $n=4096$. Exact formulas for a single random subset are known~\cite{BMR,Pach,Wang,Hu}. The formal statements are machine-checked; we welcome expert reading of the exposition and of the formal statements.

Open question: a central limit theorem for $N$, as Englund~\cite{Englund} proved for the occupancy model. This would need control of all moments of $Z-\E Z$, with cancellations at every order like the one in Theorem~\ref{thm:var}.

\section*{Acknowledgments}
The arguments, the Lean formalization and the text were developed with the assistance of Claude, an AI system made by Anthropic. The author checked the results and takes full responsibility for the content.

\end{document}